\documentclass[fleqn,preprint,3p,a4paper]{elsarticle}

\usepackage{amssymb,mathrsfs,latexsym,amsfonts}
\usepackage{amsmath}
\usepackage{amsthm}
\usepackage{dcolumn}
\usepackage{endnotes}
\usepackage{tabularx}
\usepackage[matrix,arrow]{xy}
\usepackage{wasysym}

\newtheorem{theorem}{Theorem}[section]

\newtheorem{lemma}[theorem]{Lemma}
\newtheorem{corollary}[theorem]{Corollary}

\theoremstyle{definition}
\newtheorem{definition}[theorem]{Definition}
\newtheorem{example}[theorem]{Example}
\newtheorem{remark}[theorem]{Remark}

\journal{Journal}

\begin{document}

\begin{frontmatter}



\title{On Topological Rough Groups\tnoteref{t1}}
\tnotetext[t1]{This research was supported by the National Natural Science Foundation of China (Nos. 12471070), and the Foundation of PhD start-up of Suqian University (Nos. 2024XRC003), the interdisciplinary Integration and Innovation Project of Suqian University (2025XKTD02).\\
*Corresponding author}


\author[M. Bao]{Meng Bao}
\ead{mengbao95213@163.com}
\address[M. Bao]{School of Mathematics, Suqian University, Suqian 223800, China}

\begin{abstract}
We investigate several topological and algebraic properties of topological rough groups. We construct countable strongly topological rough groups with second-countable Hausdorff upper approximation spaces that are not regular, and establish regularity when the rough group contains its identity and is open in its upper approximation. For homogeneity, we obtain compatible topological group structures under the condition $G^3=G$ with suitable continuity assumptions and give further sufficient conditions based on local translations. We characterize intersections of rough subgroups using relative saturation and quotient groups, and investigate when the closure of a rough subgroup is again a rough subgroup. In normal-subgroup-induced approximation spaces, we establish closure criteria, construct counterexamples, and give a characterization of closure preservation for Euclidean vector groups. Finally, we obtain closure estimates for open rough subgroups and prove that, for a Hausdorff topological group $G$ and a normal subgroup $N$, every open rough subgroup of $G$ with respect to $N$ is closed if and only if $G$ is discrete or $N$ is trivial. These results address Questions~1--6 of Lin, Sun, Lin and Li.
\end{abstract}





\end{frontmatter}


\section{Introduction and preliminaries}

In \cite[Questions~1--6]{LinEtAl}, Lin, Sun, Lin and Li posed several questions concerning the separation axioms, homogeneity and subgroups of topological rough groups. Question~1 asks whether there exists a Hausdorff non-regular topological rough group, while Question~2 asks whether a strongly topological rough group with a Hausdorff upper approximation space must be regular. Question~3 asks under what conditions a topological rough group is homogeneous. Li, Liu, Mou and Guo \cite{LiEtAl} subsequently constructed Hausdorff non-regular topological rough groups and investigated the regularity of strongly topological rough groups. Rough groups and homogeneous spaces have also been studied from the viewpoint of rough actions in \cite{AltassanEtAl}.

Questions~4--6 concern the extent to which familiar properties of ordinary topological groups carry over to rough subgroups. In ordinary group theory, arbitrary intersections of subgroups are subgroups, the closure of a subgroup of a topological group is a subgroup, and every open subgroup of a topological group is closed. None of these assertions holds unconditionally for rough subgroups. Sufficient conditions for intersection preservation were considered in \cite{MiaoEtAl,BagirmazEtAl}; \cite[Example~7]{LinEtAl} shows that an earlier closure assertion discussed in \cite{AlharbiEtAl} fails even when the closure lies in the original rough group. In \cite[Theorem~12]{LinEtAl}, the authors proved that an open $3$-order rough subgroup of a topological group with respect to an open normal subgroup is closed.

The paper is organized as follows. Section~\ref{sec:regularity} addresses Questions~1 and 2 through two non-regular examples and a regularity theorem. Section~\ref{sec:homogeneity} concerns Question~3 and investigates homogeneity from algebraic and topological viewpoints. In Section~\ref{sec:intersection}, we establish general and quotient-group criteria for intersections of rough subgroups in response to Question~4. Section~\ref{sec:closure} addresses Question~5 by developing closure criteria, preservation results, and counterexamples. Section~\ref{sec:openclosed} concerns Question~6 and establishes conditions under which an open rough subgroup is closed, including a characterization of the universal closedness property.

Let $(U,R)$ be an approximation space, where $U$ is a nonempty set endowed with a binary operation and $R$ is an equivalence relation on $U$. For each $x\in U$, denote its equivalence class by $[x]_R$. For a subset $A$ of $U$, its upper approximation is $\overline A=\{x\in U:[x]_R\cap A\neq\varnothing\}$. The upper approximation operator is monotone and idempotent, and $A\subseteq\overline A$. Throughout this paper, $\operatorname{cl}_X A$ and $\operatorname{int}_X A$ denote the topological closure and interior of $A$ in a space $X$, respectively, so that topological closure is distinguished from upper approximation.

We adopt the terminology of \cite[Definitions~1, 2, 5 and 6]{LinEtAl}. A nonempty subset $G$ of $U$ is called a rough group if $G^2\subseteq\overline G$, the operation is associative for triples of elements of $\overline G$, there exists a rough identity element $e\in\overline G$ satisfying $ex=xe=x$ for each $x\in\overline G$, and for every $x\in G$ there exists $x^{-1}\in G$ such that $xx^{-1}=x^{-1}x=e$. A nonempty subset $H$ of a rough group $G$ is a rough subgroup of $G$ if it is itself a rough group with respect to the same approximation relation and operation. A subset $A$ of $G$ is symmetric if $A=A^{-1}$.

A rough group $G$, endowed with the topology induced by a topology $\tau$ on $\overline G$, is a \emph{topological rough group} if the multiplication mapping $f:G\times G\to\overline G$, defined by $f(x,y)=xy$, and the inversion mapping $g:G\to G$, defined by $g(x)=x^{-1}$, are continuous. For each positive integer $n$, write $G^n=\{x_1\cdots x_n:x_1,\ldots,x_n\in G\}$ whenever the corresponding products are well-defined and independent of the choice of parentheses. In particular, associativity on triples of elements of $\overline G$ makes the notation $G^3$ unambiguous. Put $\pi:G\times G\times G\to G^3$, $\pi(x,y,z)=xyz$, and $G_0^3=\pi^{-1}(G^3\cap\overline G)$. A topological rough group $G$ is called \emph{strongly topological} if the mapping $h:G_0^3\to\overline G$, defined by $h(x,y,z)=xyz$, is continuous, where $G_0^3$ carries the subspace topology of $G\times G\times G$.

For a subset $H$ of $G$, put $H^c=\operatorname{cl}_G H$ and $H_\tau^c=\operatorname{cl}_{\overline G}H$. Then $H^c=G\cap H_\tau^c$, and the two closures coincide whenever $H_\tau^c\subseteq G$. We shall frequently use the following criterion from \cite[Theorem~1]{LinEtAl}: a nonempty subset $H$ of a rough group $G$ is a rough subgroup if and only if $H^2\subseteq\overline H$ and $H^{-1}=H$. Moreover, every rough subgroup of a topological rough group is a topological rough subgroup when endowed with the induced topology \cite[Proposition~1]{LinEtAl}.

Recall from \cite{LinEtAl} that a nonempty symmetric subset $H$ of a rough group is called $n$-order if $n=\min\{m\geq 2:H^m=H\}$, with $n=\infty$ if there is no such integer. In particular, a $2$-order subset is an ordinary group, whereas a $3$-order subset satisfies $H^3=H$ and $H^2\neq H$.

A space $X$ is regular if it is a $T_1$-space and a point and a closed set not containing it can be separated by disjoint open sets. A space $X$ is homogeneous if for any $x,y\in X$ there exists a homeomorphism $f:X\to X$ such that $f(x)=y$. We use zero-dimensionality in the sense of possessing a base consisting of clopen subsets.

\section{Regularity of topological rough groups}\label{sec:regularity}

We first construct a countable strongly topological rough group with a second-countable Hausdorff upper approximation space which is not regular, even though it is a clopen subspace of its upper approximation space. We then modify this example so that the rough identity element belongs to the rough group.

\begin{theorem}\label{thm:clopen}
There exists a countable strongly topological rough group $G$ such that $\overline G$ is a second-countable Hausdorff space and $G$ is a clopen non-regular subspace of $\overline G$.
\end{theorem}

\begin{proof}
Let $X=\mathbb Q$ and $K=\{1/n:n\in\mathbb N\}$, where $\mathbb N$ denotes the set of positive integers. Endow $X$ with the topology $\tau_X$ having the following family as a base:
$$\mathcal B=\{(a,b)\cap X:a<b,\ a,b\in\mathbb R\}\cup\{((a,b)\cap X)\setminus K:a<b,\ a,b\in\mathbb R\}.$$
Clearly, $\tau_X$ is finer than the usual topology on $\mathbb Q$, and the subfamily of $\mathcal B$ consisting of sets with rational endpoints is a countable base. Thus $X$ is a countable second-countable Hausdorff space.

However, $X$ is not regular. Indeed, $K$ is closed in $X$ and $0\notin K$. Let $V$ be an arbitrary open neighborhood of $0$ in $X$. There exists $\varepsilon>0$ such that $(( -\varepsilon,\varepsilon)\cap X)\setminus K\subseteq V$. Choose $n\in\mathbb N$ such that $1/n<\varepsilon$. Every basic open neighborhood of $1/n$ in $X$ is an ordinary rational open interval containing $1/n$, and hence meets $(( -\varepsilon,\varepsilon)\cap X)\setminus K$. Consequently, $1/n\in\operatorname{cl}_X V$, and therefore $\operatorname{cl}_X V\cap K\neq\varnothing$. It follows that $0$ and $K$ cannot be separated by disjoint open subsets of $X$. Hence $X$ is not regular.

\smallskip
\noindent\textit{Claim 1.} There exists a rough group $G$ whose upper approximation is the family of all subsets of $X$ of cardinality at most two.

Let $U=[X]^{<\omega}$ be the family of all finite subsets of $X$. Define a binary operation $*$ on $U$ by $A*B=A\triangle B$, where $A\triangle B=(A\setminus B)\cup(B\setminus A)$ denotes the symmetric difference of $A$ and $B$. Then $(U,*)$ is a Boolean group with identity element $e=\varnothing$; in particular, $A^{-1}=A$ for every $A\in U$.

Put $G=\{\{x\}:x\in X\}$ and $S=\{A\in U:|A|\leq 2\}$. Let $R$ be the equivalence relation on $U$ determined by the partition
$$U/R=\{S\}\cup\{\{A\}:A\in U\setminus S\}.$$
By the definition of the upper approximation, $\overline G=S$. Moreover, $\overline G=G\sqcup G^2$, where
$$G^2=\{\varnothing\}\cup\{\{x,y\}:x,y\in X,\ x\neq y\}.$$
Since $G^2\subseteq\overline G$, the operation $*$ is associative on $\overline G$ in the sense of the ambient operation on $U$, $e=\varnothing\in\overline G$, and $A^{-1}=A\in G$ for every $A\in G$, it follows from \cite[Definition~1]{LinEtAl} that $G$ is a rough group in the approximation space $(U,R)$.

\smallskip
\noindent\textit{Claim 2.} There exists a second-countable Hausdorff topology $\tau$ on $\overline G$ such that $G$ is a clopen non-regular subspace of $(\overline G,\tau)$.

Endow $G$ with the topology transported from $X$ by the bijection $i:X\to G$, $i(x)=\{x\}$. Thus $i$ is a homeomorphism.

Put $H=G^2$. Define a mapping $\varphi:H\to\mathbb R^2$ by
$$
\varphi(A)=
\begin{cases}
(0,0), & A=\varnothing,\\
(|x-y|,\,|x-y|(x+y)), & A=\{x,y\},\ x\neq y.
\end{cases}
$$
Clearly, $\varphi$ is well-defined. We show that $\varphi$ is injective. Suppose that $\varphi(\{x,y\})=\varphi(\{u,v\})$, where $x\neq y$ and $u\neq v$. Then $|x-y|=|u-v|>0$ and $x+y=u+v$. Two real numbers are uniquely determined as an unordered pair by their sum and the absolute value of their difference. Hence $\{x,y\}=\{u,v\}$. Furthermore, $\varphi(\{x,y\})\neq(0,0)$ whenever $x\neq y$. Therefore $\varphi$ is injective.

Endow $H$ with the topology induced by $\varphi$ from the usual topology on $\mathbb R^2$, so that $\varphi$ is a homeomorphism of $H$ onto the subspace $\varphi(H)$ of $\mathbb R^2$. Then $H$ is a second-countable metrizable space. Let $\tau$ be the topology on $\overline G=G\sqcup H$ of the topological sum of $G$ and $H$. It follows that $(\overline G,\tau)$ is a second-countable Hausdorff space and $G$ is a clopen subspace of $(\overline G,\tau)$. Since $G$ is homeomorphic to $X$, it is not regular.

\smallskip
\noindent\textit{Claim 3.} $G$ is a topological rough group.

By \cite[Definition~5]{LinEtAl}, it suffices to show that the multiplication mapping $f:G\times G\to\overline G$, defined by $f(A,B)=A*B$, and the inversion mapping $g:G\to G$, defined by $g(A)=A^{-1}$, are continuous.

Since $A^{-1}=A$ for each $A\in G$, the mapping $g$ is the identity mapping on $G$, and hence is continuous. Note that $f(G\times G)\subseteq H$. For any $x,y\in X$, we have
$$ (\varphi\circ f\circ(i\times i))(x,y)=(|x-y|,\,|x-y|(x+y)).$$
This identity also holds for $x=y$, since $\{x\}*\{x\}=e$. Since $\tau_X$ is finer than the usual topology on $\mathbb Q$, the mappings $(x,y)\mapsto |x-y|$ and $(x,y)\mapsto x+y$ are continuous on $X\times X$. Consequently, $\varphi\circ f\circ(i\times i)$ is continuous. Since $i:X\to G$ and $\varphi:H\to\varphi(H)$ are homeomorphisms and $\varphi(H)$ carries the subspace topology of $\mathbb R^2$, it follows that $f:G\times G\to H$ is continuous. Composing this mapping with the inclusion mapping $H\hookrightarrow\overline G$, we conclude that $f:G\times G\to\overline G$ is continuous. Thus $G$ is a topological rough group.

\smallskip
\noindent\textit{Claim 4.} $G$ is a strongly topological rough group.

Let $\pi:G\times G\times G\to G^3$ be defined by $\pi(A,B,C)=A*B*C$, and put $G_0^3=\pi^{-1}(G^3\cap\overline G)$. In accordance with \cite[Definition~6]{LinEtAl}, we show that the mapping $h:G_0^3\to\overline G$, defined by $h(A,B,C)=A*B*C$, is continuous.

Since $A,B,C\in G$ are singletons, if $A,B,C$ are pairwise distinct, then $|A*B*C|=3$, so $A*B*C\notin\overline G$. On the other hand, if at least two of $A,B,C$ coincide, then those two terms cancel and $A*B*C\in G\subseteq\overline G$. Consequently, $G_0^3=D_{12}\cup D_{13}\cup D_{23}$, where
$$
\begin{aligned}
D_{12}&=\{(A,B,C)\in G\times G\times G:A=B\},\\
D_{13}&=\{(A,B,C)\in G\times G\times G:A=C\},\\
D_{23}&=\{(A,B,C)\in G\times G\times G:B=C\}.
\end{aligned}
$$
Since $G$ is Hausdorff, its diagonal is closed in $G\times G$. It follows that $D_{12}$, $D_{13}$ and $D_{23}$ are closed in $G\times G\times G$, and hence are closed in $G_0^3$. Moreover, since $A*A=e$ for every $A\in G$, we have
$$
h(A,B,C)=
\begin{cases}
C, & (A,B,C)\in D_{12},\\
B, & (A,B,C)\in D_{13},\\
A, & (A,B,C)\in D_{23}.
\end{cases}
$$
The three formulas agree on the intersections of the corresponding closed sets. Thus the restrictions $h|_{D_{12}}$, $h|_{D_{13}}$ and $h|_{D_{23}}$ are compositions of the corresponding coordinate projections with the inclusion mapping $G\hookrightarrow\overline G$, and hence are continuous. By the pasting lemma for a finite closed cover, $h:G_0^3\to\overline G$ is continuous. This proves that $G$ is a strongly topological rough group.

By Claims 1--4, $G$ has all the desired properties. Moreover, $G$ is countable because it is homeomorphic to $X=\mathbb Q$.
\end{proof}

In Theorem~\ref{thm:clopen}, the rough identity element $e$ does not belong to $G$. It is natural to ask whether the regularity of a strongly topological rough group follows from the additional assumption that $e\in G$. The following example shows that this is still not the case.

\begin{theorem}\label{thm:identity}
There exists a countable strongly topological rough group $G'$ with $e\in G'$ such that $\overline{G'}$ is a second-countable Hausdorff space but $G'$ is not regular.
\end{theorem}

\begin{proof}
Let $G$ be the strongly topological rough group constructed in Theorem~\ref{thm:clopen}, and put $G'=G\cup\{e\}$. We retain the approximation space $(U,R)$ and the topology $\tau$ on $\overline G$ from the preceding construction.

Clearly, $\overline{G'}=\overline G$ and $(G')^2=\overline G$. Moreover, $A^{-1}=A$ for each $A\in G'$ and the operation is associative as an operation on the ambient group $U$. Thus $G'$ is a rough group with $e\in G'$. Since $\overline G$ is the topological sum of $G$ and $H=G^2$, and $e\in H$, the subspace $G'$ is the topological sum of $G$ and the one-point space $\{e\}$. In particular, both $G$ and $\{e\}$ are clopen in $G'$. Since regularity is hereditary and $G$ is not regular, $G'$ is not regular. Clearly, $G'$ is countable and $\overline{G'}=\overline G$ is second-countable and Hausdorff.

We first show that $G'$ is a topological rough group. The inversion mapping is again the identity mapping. Consider the multiplication mapping $f':G'\times G'\to\overline{G'}$, defined by $f'(A,B)=A*B$. The four sets $G\times G$, $G\times\{e\}$, $\{e\}\times G$ and $\{(e,e)\}$ form a finite clopen partition of $G'\times G'$. The restrictions of $f'$ to these four sets are, respectively, the original continuous multiplication mapping $f$, the first coordinate projection followed by inclusion, the second coordinate projection followed by inclusion, and a constant mapping. Hence $f'$ is continuous, and $G'$ is a topological rough group.

Now let $\pi':G'\times G'\times G'\to (G')^3$ be the three-fold product mapping and put $(G')_0^3=(\pi')^{-1}((G')^3\cap\overline{G'})$. Consider the mapping $h':(G')_0^3\to\overline{G'}$, defined by $h'(A,B,C)=A*B*C$.

Since $G$ and $\{e\}$ are clopen in $G'$, the products of three factors, each of which is either $G$ or $\{e\}$, form a finite clopen partition of $G'\times G'\times G'$. Their intersections with $(G')_0^3$ give a finite clopen partition of $(G')_0^3$, after discarding empty intersections. On $(G')_0^3\cap(G\times G\times G)=G_0^3$, the restriction of $h'$ coincides with the continuous mapping $h$ constructed in the proof of Theorem~\ref{thm:clopen}. On any of the remaining members of the partition, at least one coordinate equals $e$. Since $e$ is the identity element, the restriction of $h'$ reduces to the continuous two-fold multiplication mapping $f$, a coordinate projection followed by inclusion, or the constant mapping with value $e$. Accordingly, $h'$ is continuous on each member of the finite clopen partition. It follows that $h'$ is continuous on $(G')_0^3$.

Therefore $G'$ is a strongly topological rough group with all the desired properties.
\end{proof}

\begin{remark}
Theorems~\ref{thm:clopen} and \ref{thm:identity} give an affirmative answer to Question~1 and a negative answer to Question~2 of \cite{LinEtAl}. In fact, Theorem~\ref{thm:clopen} shows that a strongly topological rough group with a second-countable Hausdorff upper approximation space need not be regular even if it is a clopen subspace of its upper approximation space. Theorem~\ref{thm:identity} shows that the conclusion still fails when the rough identity element is required to belong to the rough group.

Note that in Theorem~\ref{thm:identity}, $G'$ is closed but not open in $\overline{G'}$. Indeed, the sequence $\{\{0,1/n\}:n\in\mathbb N\}$ is contained in $\overline{G'}\setminus G'$ and converges to $e$ in $\overline{G'}$, since $\varphi(\{0,1/n\})=(1/n,1/n^2)\to(0,0)=\varphi(e)$. Thus the two examples establish non-regularity under the two additional hypotheses separately, not under their conjunction. Indeed, the conjunction of these two hypotheses ensures regularity for a Hausdorff topological rough group, as shown in Lemma~\ref{lem:regular} below.
\end{remark}

The preceding examples show that neither of the two additional hypotheses suffices separately to ensure regularity. We next establish a local translation property and prove that their conjunction does ensure regularity.

\begin{lemma}\label{lem:partialtranslations}
Let $G$ be a topological rough group such that $G$ is open in $\overline G$. For each $a\in G$, put $D_a=\{x\in G:ax\in G\}$. Then $D_a$ is open in $G$, and the restriction $L_a|_{D_a}:D_a\to D_{a^{-1}}$ is a homeomorphism, where $L_a(x)=ax$. Moreover, if $e\in G$, then $e\in D_a$ and $L_a(e)=a$.
\end{lemma}

\begin{proof}
Since $G$ is open in $\overline G$ and the left translation $L_a:G\to\overline G$ is continuous, $D_a=L_a^{-1}(G)$ is open in $G$.

We show that $L_a|_{D_a}:D_a\to D_{a^{-1}}$ is a homeomorphism. Indeed, if $x\in D_a$, then $ax\in G$ and $a^{-1}(ax)=x\in G$, so $ax\in D_{a^{-1}}$. Conversely, if $y\in D_{a^{-1}}$, then $a^{-1}y\in G$ and $a(a^{-1}y)=y\in G$, so $a^{-1}y\in D_a$. The two restrictions $L_a|_{D_a}$ and $L_{a^{-1}}|_{D_{a^{-1}}}$ are continuous and mutually inverse. If $e\in G$, then $e\in D_a$ and $L_a(e)=a$.
\end{proof}

\begin{lemma}\label{lem:regular}
Let $G$ be a Hausdorff topological rough group such that $e\in G$ and $G$ is open in $\overline G$. Then $G$ is regular.
\end{lemma}

\begin{proof}
Let $x\in G$ and let $O$ be an arbitrary open neighborhood of $x$ in $G$. Since $G$ is open in $\overline G$, $O$ is open in $\overline G$. By continuity of multiplication at $(x,e)$, there exists an open neighborhood $W$ of $e$ in $G$ such that $xW\subseteq O$. Since $W$ is also open in $\overline G$, continuity of multiplication at $(e,e)$ and continuity of inversion give a symmetric open neighborhood $V$ of $e$ in $G$ such that $V^2\subseteq W$. As $e\in V$, we have $V\subseteq V^2\subseteq W$ and hence $xV\subseteq O\subseteq G$.

By Lemma~\ref{lem:partialtranslations} (see also \cite[Proposition~8]{LinEtAl}), $xV$ is an open neighborhood of $x$ in $G$, and $yV\cap G$ is an open neighborhood of $y$ in $G$ for each $y\in G$. Indeed, $V\cap D_y$ is an open neighborhood of $e$, and its image under the homeomorphism $L_y|_{D_y}$ is precisely $yV\cap G$.

We claim that $\operatorname{cl}_G(xV)\subseteq xV^2$. Let $y\in\operatorname{cl}_G(xV)$. Since $yV\cap G$ is a neighborhood of $y$ in $G$, we have $xV\cap yV\neq\varnothing$. Therefore there exist $v_1,v_2\in V$ such that $xv_1=yv_2$. By associativity and symmetry of $V$, $y=(xv_1)v_2^{-1}=x(v_1v_2^{-1})\in xV^2$. Hence
$$\operatorname{cl}_G(xV)\subseteq xV^2\subseteq xW\subseteq O.$$
This proves that every open neighborhood of every point of $G$ contains the closure of a smaller open neighborhood of that point. Since $G$ is Hausdorff, $G$ is regular.
\end{proof}

\section{Homogeneity of topological rough groups}\label{sec:homogeneity}

We next obtain homogeneity conditions. The first approach is based on the algebraic condition $G^3=G$, while the second uses local homeomorphisms and topological properties of $G$.

\subsection{Homogeneity and the algebraic condition $G^3=G$}

\begin{theorem}\label{thm:strong}
Let $G$ be a strongly topological rough group satisfying $G^3=G$. Then $G$ admits a topological group operation compatible with its original topology. In particular, $G$ is homogeneous.
\end{theorem}

\begin{proof}
Put $H=G^2$ and $M=G\cup H$. We first show that $M$ is a group under the original operation. By assumption and associativity, $GH=HG=G^3=G$. Moreover, for any $x,y,z,w\in G$, we have $(xy)(zw)=((xy)z)w\in G^2=H$, since $(xy)z\in G$. Thus $H^2\subseteq H$, and consequently $M$ is closed under the original operation. Since $M\subseteq\overline G$, the operation is associative on $M$.

Clearly, $e\in H$ because $xx^{-1}=e$ for every $x\in G$. Each element of $G$ has its inverse in $G$. If $u=xy\in H$ with $x,y\in G$, then $v=y^{-1}x^{-1}\in H$ and, by associativity on triples of elements of $\overline G$, we have $uv=vu=e$. Therefore every element of $M$ has an inverse in $M$, and $M$ is a group. In particular, $H$ is a subgroup of $M$.

Fix an arbitrary $a\in G$. Define a binary operation $\circ$ on $G$ by
$$x\circ y=xa^{-1}y,\qquad x,y\in G.$$
By the assumption $G^3=G$, the operation $\circ$ is well-defined. For any $x,y,z\in G$, we have $(x\circ y)\circ z=xa^{-1}ya^{-1}z=x\circ(y\circ z)$. Moreover, $a\circ x=x\circ a=x$ for every $x\in G$, and the inverse of $x$ with respect to $\circ$ is $x^{-\circ}=ax^{-1}a\in G$. Hence $(G,\circ)$ is a group with identity element $a$.

Since $G$ is strongly topological and $G^3=G$, we have $G_0^3=G\times G\times G$, and the mapping $h:G\times G\times G\to G$ defined by $h(x,y,z)=xyz$ is continuous, where the range $G$ carries its subspace topology. Therefore the mapping $(x,y)\mapsto x\circ y=h(x,a^{-1},y)$ is continuous. Furthermore, since inversion with respect to the original operation is continuous on $G$, the mapping $x\mapsto x^{-\circ}=h(a,x^{-1},a)$ is continuous.

Consequently, $(G,\circ)$ endowed with the original topology of $G$ is a topological group. In particular, $G$ is homogeneous.
\end{proof}

\begin{corollary}\label{cor:translations}
Let $G$ be a strongly topological rough group. Then the following conditions are equivalent:
\begin{enumerate}
\item $G^3=G$.
\item For every $a,b\in G$, the mapping $T_{a,b}$, defined by $T_{a,b}(x)=ba^{-1}x$ for each $x\in G$, is a homeomorphism of $G$ onto itself.
\item For every $a,b\in G$, there exists $u\in G^2$ such that the left translation $L_u:G\to G$, defined by $L_u(x)=ux$, is a homeomorphism and satisfies $L_u(a)=b$.
\end{enumerate}
\end{corollary}

\begin{proof}
$(1)\Rightarrow(2)$. By the assumption $G^3=G$, both $T_{a,b}$ and $T_{b,a}$ are self-mappings of $G$. Since $G$ is strongly topological, both mappings are continuous. Furthermore, by the group structure of $G\cup G^2$ established in the proof of Theorem~\ref{thm:strong}, $T_{a,b}\circ T_{b,a}=T_{b,a}\circ T_{a,b}=\operatorname{id}_G$. Hence $T_{a,b}$ is a homeomorphism of $G$ onto itself.

$(2)\Rightarrow(3)$. Take $u=ba^{-1}\in G^2$. Then $L_u=T_{a,b}$ and $L_u(a)=b$.

$(3)\Rightarrow(1)$. Let $x,y,z\in G$ be arbitrary. By (3), there exists $u\in G^2$ such that $uG=G$ and $uy^{-1}=x$. Since $u,y^{-1},y\in\overline G$, associativity and the rough identity property imply $u=(uy^{-1})y=xy$. Thus $xyz=uz\in G$, and hence $G^3\subseteq G$. Conversely, fixing any $a\in G$, we have $x=xaa^{-1}\in G^3$ for every $x\in G$. Consequently, $G^3=G$.
\end{proof}

The preceding corollary characterizes the homogeneity of a strongly topological rough group induced by left translations. The next result replaces the assumption of strong topological roughness by an embedding condition.

\begin{theorem}\label{thm:embedding}
Let $G$ be a topological rough group satisfying $G^3=G$. If there exists $a\in G$ such that the left translation $L_a:G\to G^2$ is a topological embedding, then $G$ is a strongly topological rough group. Consequently, $G$ admits a topological group operation compatible with its original topology.
\end{theorem}

\begin{proof}
Put $H=G^2$. As in the algebraic part of the proof of Theorem~\ref{thm:strong}, $G\cup H$ is a group, $H$ is a subgroup, and $GH=HG=G$. For each $b\in G$, we have $bG=H$. Indeed, $bG\subseteq H$, while for each $u\in H$ we have $b^{-1}u\in G$ and hence $u=b(b^{-1}u)\in bG$. Thus $L_b:G\to H$ is a continuous bijection by \cite[Proposition~7]{LinEtAl}.

By assumption, $L_a:G\to H$ is a homeomorphism. For each $c\in H$, define $T_c:G\to G$ by $T_c(x)=cx$. Since $ac\in G$, we have $T_c=L_a^{-1}\circ L_{ac}$. Hence $T_c$ is continuous. Similarly, $T_{c^{-1}}$ is continuous. Since $T_{c^{-1}}$ is the inverse of $T_c$, it follows that $T_c$ is a homeomorphism of $G$ onto itself.

For each $b\in G$, since $a^{-1}b\in H$ and $L_b=L_a\circ T_{a^{-1}b}$, it follows that $L_b:G\to H$ is a homeomorphism.

Let $f:G\times G\to H$ be the multiplication mapping. For every $x,y,z\in G$, we have
$$xyz=L_{a^{-1}}^{-1}\bigl(f(L_a^{-1}(f(x,y)),z)\bigr).$$
Indeed, $L_a^{-1}(xy)=a^{-1}xy$ and $L_{a^{-1}}^{-1}(u)=au$ for every $u\in H$. Since all the mappings in the displayed expression are continuous, the mapping $h:G\times G\times G\to G$, defined by $h(x,y,z)=xyz$, is continuous. By $G^3=G$, this establishes that $G$ is strongly topological. The last assertion follows from Theorem~\ref{thm:strong}.
\end{proof}

\begin{corollary}\label{cor:compact}
Let $G$ be a compact topological rough group satisfying $G^3=G$. If $\overline G$ is Hausdorff, then $G$ is homeomorphic to a compact Hausdorff topological group.
\end{corollary}

\begin{proof}
Fix $a\in G$. By \cite[Proposition~7]{LinEtAl}, the mapping $L_a:G\to\overline G$ is injective and continuous. Since $G$ is compact and $\overline G$ is Hausdorff, $L_a$ is a topological embedding. Moreover, $aG=G^2$, as shown in the proof of Theorem~\ref{thm:embedding}. Thus $L_a:G\to G^2$ is a topological embedding. The conclusion follows from Theorem~\ref{thm:embedding}.
\end{proof}

\subsection{From local homeomorphisms to homogeneity}

The preceding results rely on the condition $G^3=G$. In this section, we obtain homogeneity by imposing suitable topological assumptions instead.

\begin{lemma}\label{lem:clopen}
Let $X$ be a zero-dimensional Hausdorff space. Suppose that for any $x,y\in X$, there exist open neighborhoods $U_x$ and $U_y$ of $x$ and $y$, respectively, and a homeomorphism $f:U_x\to U_y$ such that $f(x)=y$. Then $X$ is homogeneous.
\end{lemma}

\begin{proof}
Let $x,y\in X$ with $x\neq y$. By assumption, there exist open neighborhoods $U_x$ and $U_y$ of $x$ and $y$, respectively, and a homeomorphism $f:U_x\to U_y$ such that $f(x)=y$. Since $X$ is zero-dimensional and Hausdorff, there exist disjoint clopen subsets $A$ and $B$ of $X$ such that $x\in A\subseteq U_x$ and $y\in B\subseteq U_y$.

Put $C=A\cap f^{-1}(B)$ and $D=f(C)=f(A)\cap B$. Since $f^{-1}(B)$ is clopen in $U_x$ and $A$ is clopen in $X$, $C$ is clopen in $X$. Similarly, $f(A)$ is clopen in $U_y$, so $D$ is clopen in $X$. Thus $C$ and $D$ are disjoint clopen subsets of $X$, with $x\in C$ and $y\in D$, and $f|_C:C\to D$ is a homeomorphism. Define a mapping $g:X\to X$ by
$$g(z)=\begin{cases}
f(z),&z\in C,\\
f^{-1}(z),&z\in D,\\
z,&z\in X\setminus(C\cup D).
\end{cases}$$
Since $C$, $D$ and $X\setminus(C\cup D)$ form a clopen partition of $X$, $g$ is continuous. Moreover, $g\circ g=\operatorname{id}_X$, and hence $g$ is a homeomorphism of $X$ onto itself satisfying $g(x)=y$. Therefore $X$ is homogeneous.
\end{proof}

\begin{theorem}\label{thm:zero}
Let $G$ be a zero-dimensional Hausdorff topological rough group such that $e\in G$ and $G$ is open in $\overline G$. Then $G$ is homogeneous.
\end{theorem}

\begin{proof}
For each $a\in G$, put $D_a=\{x\in G:ax\in G\}$. By Lemma~\ref{lem:partialtranslations}, each $D_a$ is an open neighborhood of $e$ and $L_a|_{D_a}$ is a homeomorphism onto $D_{a^{-1}}$.

Let $a,b\in G$ and put $V=D_a\cap D_b$. Then $V$ is an open neighborhood of $e$ in $G$. By Lemma~\ref{lem:partialtranslations}, $aV$ and $bV$ are open neighborhoods of $a$ and $b$, respectively, in $G$. Moreover, the mapping
$$L_b|_V\circ (L_a|_V)^{-1}:aV\longrightarrow bV$$
is a homeomorphism taking $a$ to $b$. By Lemma~\ref{lem:clopen}, $G$ is homogeneous.
\end{proof}

We next show that, in the countable case, zero-dimensionality in Theorem~\ref{thm:zero} can be omitted, using the regularity result established in Lemma~\ref{lem:regular}.

\begin{theorem}\label{thm:countable}
Let $G$ be a countable Hausdorff topological rough group such that $e\in G$ and $G$ is open in $\overline G$. Then $G$ is homogeneous.
\end{theorem}

\begin{proof}
By Lemma~\ref{lem:regular}, $G$ is regular. Since $G$ is countable, it is Lindel\"of. As every regular Lindel\"of space is normal, $G$ is normal.

Let $x\in O$, where $O$ is an open subset of $G$. By Urysohn's lemma, there exists a continuous mapping $f:G\to[0,1]$ such that $f(x)=0$ and $f(G\setminus O)\subseteq\{1\}$. Since $G$ is countable, so is $f(G)$. Choose $t\in(0,1)\setminus f(G)$. Then $V=f^{-1}([0,t))$ is clopen in $G$, because $t\notin f(G)$, and $x\in V\subseteq O$. Consequently, $G$ is zero-dimensional. The conclusion now follows from Theorem~\ref{thm:zero}.
\end{proof}

\subsection{Two examples}

The following examples show that neither the local translation property alone nor the algebraic condition $G^3=G$ alone ensures homogeneity.

\begin{example}\label{ex:open}
There exists a strongly topological rough group $G$ such that $e\in G$, $G$ is open in $\overline G$, and $\overline G$ is a compact metrizable topological group, but $G$ is not homogeneous.
\end{example}

\begin{proof}
Let $U=\mathbb T\times\mathbb Z_2$ be the product topological group, where $\mathbb T$ denotes the circle group and $\mathbb Z_2$ is the two-element discrete group. Let $V$ be a nonempty proper symmetric open arc of $\mathbb T$ containing $1$, and put
$$G=(\mathbb T\times\{0\})\cup(V\times\{1\}).$$
Let $R$ be the equivalence relation on $U$ with a single equivalence class $U$. Then $\overline G=U$. Clearly, $G$ is symmetric, $G$ is open in $U$, and the identity element $e=(1,0)$ belongs to $G$. Since $G^2\subseteq\overline G=U$, $G$ is a rough group. The multiplication, inversion and three-fold multiplication mappings of $G$ are restrictions of the corresponding continuous mappings of $U$. Consequently, $G$ is a strongly topological rough group, and $\overline G$ is a compact metrizable topological group.

However, $\mathbb T\times\{0\}$ and $V\times\{1\}$ are precisely the two connected components of $G$. The former is compact, whereas the latter is not compact. Since a homeomorphism maps each connected component onto a connected component and preserves compactness, no homeomorphism of $G$ onto itself can take a point of $\mathbb T\times\{0\}$ to a point of $V\times\{1\}$. Therefore $G$ is not homogeneous.
\end{proof}

\begin{example}\label{ex:three}
There exists a topological rough group $G$ satisfying $G^3=G$ such that $\overline G$ is metrizable but $G$ is not homogeneous.
\end{example}

\begin{proof}
Let $U=\mathbb R\times\mathbb Z_2$ be the additive group, and put $G=\mathbb R\times\{1\}$. Let $R$ be the equivalence relation on $U$ with a single equivalence class $U$, so that $\overline G=U$. In particular, $G$ is a rough group with rough identity element $e=(0,0)\in\overline G$.

Endow $\mathbb R\times\{0\}$ with the usual Euclidean topology. Endow $G$ with the topology of the topological sum of the singleton $\{(0,1)\}$ and the space $(\mathbb R\setminus\{0\})\times\{1\}$, where the latter carries its usual Euclidean subspace topology. Finally, endow $U$ with the topology of the topological sum of $\mathbb R\times\{0\}$ and $G$. Clearly, $\overline G$ is metrizable and $G$ is a clopen subspace of $\overline G$. Moreover, $G+G=\mathbb R\times\{0\}$ and $G+G+G=G$.

The addition mapping $f:G\times G\to\overline G$ is continuous. Indeed, the topology of $G$ is finer than the usual Euclidean topology and the image $f(G\times G)$ is contained in $\mathbb R\times\{0\}$, which carries the usual Euclidean topology. The inversion mapping $(x,1)\mapsto(-x,1)$ is also continuous because it is continuous on the two clopen summands of $G$. Therefore $G$ is a topological rough group satisfying $G^3=G$, in multiplicative notation.

However, $(0,1)$ is an isolated point of $G$, whereas all other points of $G$ are non-isolated. Hence $G$ is not homogeneous. In particular, by Theorem~\ref{thm:strong}, $G$ cannot be strongly topological. This can also be seen directly: the sequence of triples $((1+1/n,1),(1,1),(-2,1))$ converges in $G\times G\times G$ to $((1,1),(1,1),(-2,1))$, but the corresponding three-fold sums $(1/n,1)$ do not converge to the isolated point $(0,1)$ in $\overline G$.
\end{proof}

\begin{remark}
Theorem~\ref{thm:strong} and Corollary~\ref{cor:translations} describe how the algebraic condition $G^3=G$ yields homogeneity through translations in a strongly topological rough group. Theorem~\ref{thm:embedding} and Corollary~\ref{cor:compact} provide corresponding sufficient conditions for ordinary topological rough groups. Theorems~\ref{thm:zero} and \ref{thm:countable} give topological sufficient conditions without the assumption $G^3=G$. Example~\ref{ex:open} shows that $e\in G$ and the openness of $G$ in $\overline G$ alone do not imply homogeneity, even when $G$ is strongly topological and $\overline G$ is a compact metrizable topological group. Example~\ref{ex:three} shows that strong topological roughness cannot simply be omitted from Theorem~\ref{thm:strong}, even when $\overline G$ is metrizable. These results give several sufficient conditions in response to Question~3 of \cite{LinEtAl}; they do not constitute a characterization of homogeneity under arbitrary homeomorphisms for all topological rough groups.
\end{remark}

\section{Intersections of rough subgroups}\label{sec:intersection}

\subsection{A general criterion and relative saturation}

The equality $\overline{H_1\cap H_2}=\overline{H_1}\cap\overline{H_2}$ is a sufficient condition for the nonempty intersection of two rough subgroups to be a rough subgroup. The next theorem describes precisely which equivalence classes are relevant to the intersection problem.

\begin{theorem}\label{thm:intersection}
Let $G$ be a rough group in an approximation space $(U,R)$, and let $H_1,H_2$ be two rough subgroups of $G$ with $H_1\cap H_2\neq\varnothing$. Put $H=H_1\cap H_2$. Then the following conditions are equivalent:
\begin{enumerate}
\item $H$ is a rough subgroup of $G$.
\item $\overline{H^2}\subseteq\overline H$.
\item $H^2\cap((\overline{H_1}\cap\overline{H_2})\setminus\overline H)=\varnothing$.
\item For every equivalence class $C\in U/R$ with $C\cap H^2\neq\varnothing$, we have $C\cap H_1\cap H_2\neq\varnothing$.
\item For every equivalence class $C\in U/R$ satisfying $C\cap H_i\neq\varnothing$ for $i=1,2$ and $C\cap H_1\cap H_2=\varnothing$, we have $C\cap H^2=\varnothing$.
\end{enumerate}
\end{theorem}

\begin{proof}
Since $H_1$ and $H_2$ are rough subgroups of $G$, both are symmetric. Consequently, $H^{-1}=H_1^{-1}\cap H_2^{-1}=H_1\cap H_2=H$. Moreover, $H^2\subseteq H_1^2\cap H_2^2\subseteq\overline{H_1}\cap\overline{H_2}$. It follows from the rough subgroup criterion that $H$ is a rough subgroup of $G$ if and only if $H^2\subseteq\overline H$.

Since the upper approximation operator is monotone and idempotent, $H^2\subseteq\overline H$ is equivalent to $\overline{H^2}\subseteq\overline H$. Thus (1) and (2) are equivalent.

Since $H^2\subseteq\overline{H_1}\cap\overline{H_2}$, the inclusion $H^2\subseteq\overline H$ is equivalent to condition (3).

By the definition of the upper approximation, $x\in\overline H$ if and only if $[x]_R\cap H\neq\varnothing$. It follows that $H^2\subseteq\overline H$ is equivalent to condition (4).

Finally, let $C$ be an equivalence class meeting $H^2$. Since $H^2\subseteq\overline{H_1}\cap\overline{H_2}$, we have $C\cap H_i\neq\varnothing$ for $i=1,2$. Therefore (4) and (5) are equivalent.
\end{proof}

Theorem~\ref{thm:intersection} shows that the sufficient condition $\overline{H_1\cap H_2}=\overline{H_1}\cap\overline{H_2}$ can be replaced by the weaker, necessary and sufficient condition
$$(H_1\cap H_2)^2\cap\bigl((\overline{H_1}\cap\overline{H_2})\setminus\overline{H_1\cap H_2}\bigr)=\varnothing.$$
Thus an equivalence class meeting both $H_1$ and $H_2$ but not their intersection is an obstruction only if it meets the set of products of elements of $H_1\cap H_2$.

\begin{definition}\label{def:sat}
Let $G$ be a rough group. A subset $A\subseteq G$ is called relatively $R$-saturated in $G$ if $A=G\cap\overline A$.
\end{definition}

In other words, $A$ is relatively $R$-saturated in $G$ if for each equivalence class $C\in U/R$ meeting $A$, one has $C\cap G\subseteq A$.

\begin{theorem}\label{thm:saturation}
Let $H_1,H_2$ be two rough subgroups of a rough group $G$. If one of $H_1,H_2$ is relatively $R$-saturated in $G$, then $H_1\cap H_2$ is a rough subgroup of $G$.
\end{theorem}

\begin{proof}
Without loss of generality, assume that $H_1=G\cap\overline{H_1}$. Since $e\in\overline{H_1}\cap\overline{H_2}$, there exists $x\in H_2\cap[e]_R$. As $x\in G\cap\overline{H_1}=H_1$, we have $x\in H_1\cap H_2$. In particular, $H_1\cap H_2\neq\varnothing$.

We show that $\overline{H_1\cap H_2}=\overline{H_1}\cap\overline{H_2}$. The inclusion $\overline{H_1\cap H_2}\subseteq\overline{H_1}\cap\overline{H_2}$ follows from monotonicity. Conversely, let $y\in\overline{H_1}\cap\overline{H_2}$. Since $y\in\overline{H_2}$, there exists $z\in[y]_R\cap H_2$. Moreover, $y\in\overline{H_1}$ implies $[y]_R\subseteq\overline{H_1}$. Thus $z\in G\cap\overline{H_1}=H_1$, so $z\in[y]_R\cap H_1\cap H_2$. Consequently, $y\in\overline{H_1\cap H_2}$, and the desired equality follows. By Theorem~\ref{thm:intersection}, $H_1\cap H_2$ is a rough subgroup of $G$.
\end{proof}

\begin{corollary}\label{cor:fibercomparable}
Let $G$ be a rough group and let $H_1,H_2$ be two rough subgroups of $G$. Suppose that for every equivalence class $C\in U/R$ meeting both $H_1$ and $H_2$, either $C\cap H_1\subseteq C\cap H_2$ or $C\cap H_2\subseteq C\cap H_1$. Then $H_1\cap H_2$ is a rough subgroup of $G$.
\end{corollary}

\begin{proof}
By assumption, every equivalence class meeting both $H_1$ and $H_2$ also meets $H_1\cap H_2$. In particular, the equivalence class containing $e$ meets $H_1\cap H_2$. Hence $H_1\cap H_2\neq\varnothing$ and $\overline{H_1\cap H_2}=\overline{H_1}\cap\overline{H_2}$. The conclusion follows from the rough subgroup criterion.
\end{proof}

\begin{corollary}\label{cor:connected}
Let $G$ be a topological rough group such that $C\cap G$ is connected for every equivalence class $C\in U/R$ meeting $G$. If $H_1$ is a clopen rough subgroup of $G$ and $H_2$ is an arbitrary rough subgroup of $G$, then $H_1\cap H_2$ is a topological rough subgroup of $G$.
\end{corollary}

\begin{proof}
Since $H_1$ is clopen in $G$, for every equivalence class $C\in U/R$ meeting $G$, the set $C\cap H_1$ is clopen in the connected space $C\cap G$. Hence either $C\cap H_1=\varnothing$ or $C\cap H_1=C\cap G$. Therefore $H_1=G\cap\overline{H_1}$. By Theorem~\ref{thm:saturation}, $H_1\cap H_2$ is a rough subgroup of $G$. It is a topological rough subgroup with the induced topology by \cite[Proposition~1]{LinEtAl}.
\end{proof}

\subsection{A quotient-group characterization}

We now consider the approximation spaces induced by normal subgroups as in \cite[Definition~7]{LinEtAl}. Let $U$ be a group, let $N$ be a normal subgroup of $U$, and let $q:U\to U/N$ be the natural quotient homomorphism. The equivalence relation is defined by $xRy$ if and only if $xN=yN$. For every subset $A$ of $U$, we have
$$\overline A=AN=q^{-1}(q(A)).$$

\begin{lemma}\label{lem:quotient}
Let $N$ be a normal subgroup of a group $U$, and let $R$ denote the equivalence relation induced by $N$. A nonempty symmetric subset $H$ of $U$ is a rough group if and only if $q(H)$ is a subgroup of $U/N$.
\end{lemma}

\begin{proof}
Suppose that $H$ is a rough group. Then $H^2\subseteq\overline H=HN$. Consequently, $q(H)q(H)=q(H^2)\subseteq q(HN)=q(H)$. Moreover, since $H^{-1}=H$, we have $q(H)^{-1}=q(H)$. Therefore $q(H)$ is a subgroup of $U/N$.

Conversely, suppose that $q(H)$ is a subgroup of $U/N$. For every $x,y\in H$, we have $q(xy)=q(x)q(y)\in q(H)$. Hence $xy\in q^{-1}(q(H))=\overline H$. The ambient group operation is associative, and the identity belongs to $\overline H$ because $xx^{-1}\in H^2\subseteq\overline H$ for any $x\in H$. Since $H$ is nonempty and symmetric, it is a rough group.
\end{proof}

In particular, if $G$ is a rough group with respect to $N$, then $q(G)$ is a subgroup of $U/N$ and $\overline G=GN=q^{-1}(q(G))$ is an ordinary subgroup of $U$.

\begin{theorem}\label{thm:quotientintersection}
Let $G$ be a rough group with respect to a normal subgroup $N$ of a group $U$, and let $H_1,H_2$ be two rough subgroups of $G$ with $H_1\cap H_2\neq\varnothing$. Put $L=q(H_1)\cap q(H_2)$ and
$$S=\{uN\in L:uN\cap H_1\cap H_2\neq\varnothing\}.$$
Then the following conditions are equivalent:
\begin{enumerate}
\item $H_1\cap H_2$ is a rough subgroup of $G$.
\item $S$ is a subgroup of $L$.
\item $q(H_1\cap H_2)$ is a subgroup of $q(H_1)\cap q(H_2)$.
\item $(H_1\cap H_2)N$ is a subgroup of $H_1N\cap H_2N$.
\end{enumerate}
\end{theorem}

\begin{proof}
By Lemma~\ref{lem:quotient}, $q(H_1)$ and $q(H_2)$ are subgroups of $U/N$, and hence $L$ is a subgroup of $U/N$. Since $H_1\cap H_2$ is a nonempty symmetric subset of $U$, it follows from Lemma~\ref{lem:quotient} that $H_1\cap H_2$ is a rough subgroup of $G$ if and only if $q(H_1\cap H_2)$ is a subgroup of $U/N$. Moreover, $q(H_1\cap H_2)\subseteq L$. This proves the equivalence of (1) and (3).

Clearly, $S=q(H_1\cap H_2)$, proving the equivalence of (2) and (3). Finally, we have $q^{-1}(S)=(H_1\cap H_2)N$ and $q^{-1}(L)=H_1N\cap H_2N$. The equivalence of (2) and (4) follows from the subgroup correspondence theorem.
\end{proof}

\subsection{Two finite examples}

The example given in \cite[Section~5]{LinEtAl} to illustrate that the equality $\overline{H_1\cap H_2}=\overline{H_1}\cap\overline{H_2}$ is not necessary has $H_1\cap H_2=\varnothing$. Since a rough subgroup is required to be nonempty under \cite[Definition~2]{LinEtAl}, we give an example with a nontrivial intersection instead. We then show that even equality of the upper approximations of the two rough subgroups is not sufficient for their intersection to be a rough subgroup.

\begin{example}\label{ex:strict}
There exist two rough subgroups $H_1,H_2$ of a finite discrete Abelian topological group $G$ such that $H_1\cap H_2$ is a nontrivial rough subgroup of $G$, but
$$\overline{H_1\cap H_2}\subsetneq\overline{H_1}\cap\overline{H_2}.$$
\end{example}

\begin{proof}
Let $Q=\mathbb Z_2\times\mathbb Z_2=\{0,a,b,a+b\}$, where $a$ and $b$ are the two canonical generators, and put $U=Q\times\mathbb Z_2$ endowed with the discrete topology. Let $N=\{0\}\times\mathbb Z_2$, and let $R$ be the equivalence relation induced by $N$. Write $G=U$ and identify the quotient homomorphism $q:U\to U/N$ with the first coordinate projection onto $Q$.

Put $H_1=Q\times\{0\}$ and $H_2=\{(0,0),(a,0),(b,1),(a+b,1)\}$. Clearly, both $H_1$ and $H_2$ are ordinary subgroups of $G$, and hence are rough subgroups of $G$. Moreover, $q(H_1)=q(H_2)=Q$, so $\overline{H_1}=\overline{H_2}=U$.

However, $H_1\cap H_2=\{(0,0),(a,0)\}$ is a nontrivial ordinary subgroup of $G$, and thus is a rough subgroup, whereas
$$\overline{H_1\cap H_2}=\{0,a\}\times\mathbb Z_2\subsetneq U=\overline{H_1}\cap\overline{H_2}.$$
This completes the construction.
\end{proof}

\begin{example}\label{ex:notintersection}
There exist two clopen rough subgroups $H_1,H_2$ of a finite discrete Abelian topological group $G$ such that $e\in H_1\cap H_2$ and $\overline{H_1}=\overline{H_2}$, but $H_1\cap H_2$ is not a rough subgroup of $G$. Moreover, one of the two rough subgroups is an ordinary subgroup of $G$.
\end{example}

\begin{proof}
Take the same group $G$, normal subgroup $N$ and approximation relation $R$ as in Example~\ref{ex:strict}. Put $H_1=Q\times\{0\}$ and $H_2=\{(0,0),(a,0),(b,0),(a+b,1)\}$. Clearly, $H_1$ is an ordinary subgroup of $G$. Since every element of $U$ is its own inverse, both $H_1$ and $H_2$ are symmetric. Moreover, $q(H_1)=q(H_2)=Q$. Hence, by Lemma~\ref{lem:quotient}, both are rough subgroups of $G$, and $\overline{H_1}=\overline{H_2}=U$. Since $G$ is discrete, these rough subgroups are clopen and topological.

However, $H_1\cap H_2=\{(0,0),(a,0),(b,0)\}$, so $q(H_1\cap H_2)=\{0,a,b\}$, which is not a subgroup of $Q$ because $a+b\notin\{0,a,b\}$. By Theorem~\ref{thm:quotientintersection}, $H_1\cap H_2$ is not a rough subgroup of $G$.
\end{proof}

\subsection{Characterizations of the intersection-preservation property}

We next consider when the family of all rough subgroups of a group $U$ with respect to a fixed normal subgroup $N$ is closed under nonempty intersections.

\begin{theorem}\label{thm:allintersection}
Let $U$ be a group and let $N$ be a normal subgroup of $U$. Consider the approximation space induced by $N$. Then the following conditions are equivalent:
\begin{enumerate}
\item The intersection of any two rough subgroups of $U$ with nonempty intersection is a rough subgroup of $U$.
\item The intersection of every nonempty family of rough subgroups of $U$ with nonempty intersection is a rough subgroup of $U$.
\item Either $N=\{e\}$ or $N=U$.
\end{enumerate}
\end{theorem}

\begin{proof}
The implication $(2)\Rightarrow(1)$ is immediate.

$(1)\Rightarrow(3)$. Suppose that $\{e\}\subsetneq N\subsetneq U$. Fix $n\in N\setminus\{e\}$, and put
$$H_1=(U\setminus N)\cup\{e\},\qquad H_2=(U\setminus N)\cup\{n,n^{-1}\}.$$
Since $N$ is a subgroup of $U$, both $H_1$ and $H_2$ are symmetric. Moreover, $q(H_1)=q(H_2)=U/N$. Hence, by Lemma~\ref{lem:quotient}, both are rough subgroups of $U$.

However, $H_1\cap H_2=U\setminus N\neq\varnothing$. Since $U\setminus N$ is saturated with respect to $R$, we have $\overline{H_1\cap H_2}=U\setminus N$. Choose $x\in U\setminus N$. Then $x,x^{-1}\in H_1\cap H_2$, but $xx^{-1}=e\notin\overline{H_1\cap H_2}$. This shows that $H_1\cap H_2$ is not a rough subgroup of $U$, a contradiction.

$(3)\Rightarrow(2)$. If $N=\{e\}$, then the rough subgroups of $U$ are precisely its ordinary subgroups, whose intersections are subgroups. If $N=U$, every nonempty symmetric subset of $U$ is a rough subgroup. Since an arbitrary intersection of symmetric subsets is symmetric, the conclusion also holds in this case.
\end{proof}

The preceding proof uses two rough subgroups that do not both contain the identity. The next theorem gives a characterization for rough subgroups containing the identity under the additional assumption $|N|\geq3$.

\begin{theorem}\label{thm:identityintersection}
Let $N$ be a normal subgroup of a group $U$ with $|N|\geq3$. Then the following conditions are equivalent:
\begin{enumerate}
\item The intersection of any two rough subgroups of $U$ with respect to $N$ containing $e$ is a rough subgroup of $U$.
\item Every symmetric subset of $U/N$ containing the identity element is a subgroup of $U/N$.
\item $|U/N|\leq3$.
\end{enumerate}
\end{theorem}

\begin{proof}
Put $Q=U/N$ and denote its identity element by $1_Q$.

$(2)\Rightarrow(1)$. Let $H_1,H_2$ be rough subgroups of $U$ containing $e$. Since $q(H_1\cap H_2)$ is a symmetric subset of $Q$ containing $1_Q$, it is a subgroup of $Q$ by (2). By Lemma~\ref{lem:quotient}, $H_1\cap H_2$ is a rough subgroup of $U$.

$(1)\Rightarrow(2)$. Let $S$ be an arbitrary symmetric subset of $Q$ containing $1_Q$. We construct two symmetric subsets $H_1,H_2$ of $U$ such that $q(H_1)=q(H_2)=Q$ and $H_1\cap H_2=q^{-1}(S)$.

Since $S$ is symmetric, $Q\setminus S$ is also symmetric. Consider the orbits of the inversion mapping $t\mapsto t^{-1}$ on $Q\setminus S$.

If an orbit consists of two distinct elements $t,t^{-1}$, choose two distinct elements $x_t,y_t\in q^{-1}(t)$. Then $\{x_t,x_t^{-1}\}$ and $\{y_t,y_t^{-1}\}$ are disjoint nonempty symmetric subsets of $q^{-1}(\{t,t^{-1}\})$, each meeting both fibers.

If an orbit consists of a single element $t=t^{-1}$, the fiber $q^{-1}(t)$ is invariant under inversion. Since $|q^{-1}(t)|=|N|\geq3$ and each orbit of inversion on this fiber has at most two elements, the fiber contains two disjoint nonempty symmetric subsets.

Taking the unions of the first and second selected symmetric subsets over all inversion orbits on $Q\setminus S$, respectively, we obtain disjoint symmetric subsets $A_1,A_2$ of $q^{-1}(Q\setminus S)$ such that $q(A_1)=q(A_2)=Q\setminus S$. If $Q\setminus S=\varnothing$, take $A_1=A_2=\varnothing$.

Put $H_i=q^{-1}(S)\cup A_i$ for $i=1,2$. Then $H_i$ is symmetric, $e\in H_i$, and $q(H_i)=Q$. By Lemma~\ref{lem:quotient}, both $H_1$ and $H_2$ are rough subgroups of $U$. Moreover, $H_1\cap H_2=q^{-1}(S)$. By (1), $H_1\cap H_2$ is a rough subgroup. Applying Lemma~\ref{lem:quotient} again, we conclude that $S=q(H_1\cap H_2)$ is a subgroup of $Q$.

$(2)\Rightarrow(3)$. Suppose that $|Q|>3$. If $Q$ contains an element $a$ of finite order greater than three or of infinite order, then the set $\{1_Q,a,a^{-1}\}$ is symmetric and contains $1_Q$, but is not a subgroup because $a^2\notin\{1_Q,a,a^{-1}\}$. This contradicts (2).

Therefore every nonidentity element of $Q$ has order two or three. Choose a nonidentity element $a\in Q$ and an element $b\in Q\setminus\langle a\rangle$, and put $S=\{1_Q,a,a^{-1},b,b^{-1}\}$. Clearly, $S$ is symmetric and contains $1_Q$. However, $ab\notin S$. Indeed, $ab\in\{1_Q,a,a^{-1}\}$ implies $b\in\langle a\rangle$, a contradiction. The equality $ab=b$ implies $a=1_Q$, and the equality $ab=b^{-1}$ implies $a=b^{-2}$. Since $b$ has order two or three, the latter implies either $a=1_Q$ or $a=b$, again a contradiction. Thus $S$ is not a subgroup of $Q$, contradicting (2). Hence $|Q|\leq3$.

$(3)\Rightarrow(2)$. Every group of order at most three is cyclic, and every symmetric subset of such a group containing its identity element is a subgroup. This completes the proof.
\end{proof}

\begin{remark}
Theorems~\ref{thm:intersection} and \ref{thm:quotientintersection} give general and quotient-group criteria for Question~4; Theorems~\ref{thm:allintersection} and \ref{thm:identityintersection} establish stronger characterizations of intersection preservation. The identity-containing intersection characterization in Theorem~\ref{thm:identityintersection} assumes $|N|\geq 3$; no classification for all normal subgroups of order two is asserted there.
\end{remark}

\section{Closures of rough subgroups}\label{sec:closure}

\subsection{General closure criteria and closed approximation quotient mappings}

We now turn to Question~5 of \cite{LinEtAl}. Recall that $H_\tau^c$ and $H^c$ denote the closures of $H$ in $\overline G$ and $G$, respectively. Even if $H_\tau^c\subseteq G$, $H_\tau^c$ need not be a rough subgroup, as shown in \cite[Example~7]{LinEtAl}. We first identify the precise obstruction and then obtain sufficient conditions for the desired conclusion.

\begin{lemma}\label{lem:productclosure}
Let $G$ be a topological rough group and let $H$ be a rough subgroup of $G$. Put $F=\operatorname{cl}_G H$. Then $F^{-1}=F$ and
$$\operatorname{cl}_{\overline G}(F^2)=\operatorname{cl}_{\overline G}(H^2).$$
\end{lemma}

\begin{proof}
Since the inversion mapping on $G$ is a homeomorphism and $H^{-1}=H$, we have $F^{-1}=\operatorname{cl}_G(H^{-1})=\operatorname{cl}_G H=F$.

Moreover, $F\times F=\operatorname{cl}_{G\times G}(H\times H)$. By continuity of the multiplication mapping $f:G\times G\to\overline G$,
$$F^2=f(F\times F)\subseteq\operatorname{cl}_{\overline G}(f(H\times H))=\operatorname{cl}_{\overline G}(H^2).$$
On the other hand, $H^2\subseteq F^2$. Taking closures in $\overline G$ yields $\operatorname{cl}_{\overline G}(F^2)=\operatorname{cl}_{\overline G}(H^2)$.
\end{proof}

\begin{theorem}\label{thm:closurecriterion}
Let $G$ be a topological rough group and let $H$ be a rough subgroup of $G$ such that $H_\tau^c\subseteq G$. Put $F=H_\tau^c$. Then the following conditions are equivalent:
\begin{enumerate}
\item $F$ is a topological rough subgroup of $G$.
\item $F^2\subseteq\overline F$.
\item $F^2\cap(\operatorname{cl}_{\overline G}(H^2)\setminus\overline F)=\varnothing$.
\item $F^2\cap(\operatorname{cl}_{\overline G}\overline H\setminus\overline F)=\varnothing$.
\item Every equivalence class $C\in U/R$ meeting $F^2$ also meets $F$.
\end{enumerate}
\end{theorem}

\begin{proof}
Since $H_\tau^c\subseteq G$, we have $F=H_\tau^c=H^c$. By Lemma~\ref{lem:productclosure}, $F^{-1}=F$. As $F$ is nonempty, the rough subgroup criterion and \cite[Proposition~1]{LinEtAl} show that $F$ is a topological rough subgroup of $G$ if and only if $F^2\subseteq\overline F$. This proves the equivalence of (1) and (2).

By Lemma~\ref{lem:productclosure} and the inclusion $H^2\subseteq\overline H$, we have
$$F^2\subseteq\operatorname{cl}_{\overline G}(H^2)\subseteq\operatorname{cl}_{\overline G}\overline H.$$
Hence (2), (3) and (4) are equivalent. Finally, by the definition of the upper approximation, $xy\in\overline F$ if and only if $[xy]_R\cap F\neq\varnothing$. Therefore (2) and (5) are equivalent.
\end{proof}

In particular, a sufficient condition in Theorem~\ref{thm:closurecriterion} is the inclusion
$$\operatorname{cl}_{\overline G}\overline H\subseteq\overline{H_\tau^c}.$$
This inclusion identifies the relation between topological closure and upper approximation that is needed in the usual closure argument.

Let $p:\overline G\to\overline G/R$ denote the natural quotient mapping for the restriction of $R$ to $\overline G$, where $\overline G/R$ is given the quotient topology. Since $\overline G$ is saturated in $U$, for each $A\subseteq\overline G$ we have $\overline A=p^{-1}(p(A))$.

\begin{theorem}\label{thm:closedquotient}
Let $G$ be a topological rough group and let $H$ be a rough subgroup of $G$ with $H_\tau^c\subseteq G$. If the natural quotient mapping $p:\overline G\to\overline G/R$ is closed, then $H_\tau^c$ is a topological rough subgroup of $G$.
\end{theorem}

\begin{proof}
Put $F=H_\tau^c$. Since $F$ is closed in $\overline G$ and $p$ is a closed mapping, $p(F)$ is closed in $\overline G/R$. Consequently, $\overline F=p^{-1}(p(F))$ is closed in $\overline G$. Moreover, $H\subseteq F$ implies $\overline H\subseteq\overline F$. Hence $\operatorname{cl}_{\overline G}\overline H\subseteq\overline F$. By Lemma~\ref{lem:productclosure},
$$F^2\subseteq\operatorname{cl}_{\overline G}(H^2)\subseteq\operatorname{cl}_{\overline G}\overline H\subseteq\overline F.$$
Since $F\subseteq G$ and $F$ is symmetric by Lemma~\ref{lem:productclosure}, $F$ is a topological rough subgroup of $G$.
\end{proof}

\begin{corollary}\label{cor:closedupper}
Let $G$ be a topological rough group and let $H$ be a rough subgroup of $G$ satisfying $H_\tau^c\subseteq G$. If $\overline H$ is closed in $\overline G$, then $H_\tau^c$ is a topological rough subgroup of $G$.
\end{corollary}

\begin{proof}
Since $\overline H$ is closed in $\overline G$, we have $\operatorname{cl}_{\overline G}\overline H=\overline H\subseteq\overline{H_\tau^c}$. The conclusion follows from Theorem~\ref{thm:closurecriterion}.
\end{proof}

\begin{corollary}\label{cor:compactspace}
Let $G$ be a topological rough group such that $\overline G$ is compact and $R\cap(\overline G\times\overline G)$ is closed in $\overline G\times\overline G$. If $H$ is a rough subgroup of $G$ satisfying $H_\tau^c\subseteq G$, then $H_\tau^c$ is a topological rough subgroup of $G$.
\end{corollary}

\begin{proof}
Let $A$ be a closed subset of $\overline G$. Since $\overline G$ is compact, $A$ is compact. Moreover,
$$\overline A=\operatorname{pr}_2\bigl((A\times\overline G)\cap R\bigr).$$
The set $(A\times\overline G)\cap R$ is closed in $A\times\overline G$. Since $A$ is compact, the projection of $A\times\overline G$ onto the second factor is a closed mapping. Hence $\overline A$ is closed in $\overline G$. As $p^{-1}(p(A))=\overline A$ for every $A\subseteq\overline G$, the definition of the quotient topology shows that $p:\overline G\to\overline G/R$ is closed. The conclusion follows from Theorem~\ref{thm:closedquotient}.
\end{proof}

In particular, if $G$ is closed in $\overline G$, then the containment $H_\tau^c\subseteq G$ in the preceding results holds automatically for every subset $H$ of $G$.

\subsection{Closures in approximation spaces induced by normal subgroups}

In this subsection, $U$ is a topological group, $N$ is a normal subgroup of $U$, and $q:U\to U/N$ is the natural quotient homomorphism, where $U/N$ carries the quotient topology. All the spaces considered below carry their topologies inherited from the ambient topological group. As observed after Lemma~\ref{lem:quotient}, if $G$ is a rough group with respect to $N$, then $\overline G=GN$ is an ordinary subgroup of $U$, and hence a topological group in the induced topology. Thus $H_\tau^c=\operatorname{cl}_{GN}H$ is defined even when it is not contained in $G$.

\begin{theorem}\label{thm:quotientclosure}
Let $G$ be a topological rough group with respect to a normal subgroup $N$ of a topological group $U$, and let $H$ be a rough subgroup of $G$. Put $F=H_\tau^c$. Then the following conditions are equivalent:
\begin{enumerate}
\item $F$ is a topological rough group with respect to $N$.
\item $q(F)$ is a subgroup of $q(G)$.
\item $FN$ is a subgroup of $GN$.
\end{enumerate}
If, in addition, $F\subseteq G$, then each of these conditions is equivalent to $F$ being a topological rough subgroup of $G$.
\end{theorem}

\begin{proof}
Since $GN$ is a topological subgroup of $U$, inversion on $GN$ is a homeomorphism. As $H$ is symmetric, $F=\operatorname{cl}_{GN}H$ is symmetric.

By Lemma~\ref{lem:quotient}, the nonempty symmetric set $F$ is a rough group with respect to $N$ if and only if $q(F)$ is a subgroup of $U/N$, or equivalently, a subgroup of $q(G)$. Moreover, whenever $F$ is a rough group, its multiplication and inversion mappings are restrictions of the corresponding continuous mappings of $U$. Hence it is a topological rough group with its induced topology. This proves the equivalence of (1) and (2).

Since $q^{-1}(q(F))=FN$ and $q^{-1}(q(G))=GN$, the equivalence of (2) and (3) follows from the subgroup correspondence theorem. The last assertion follows immediately when $F\subseteq G$.
\end{proof}

The next theorem extends the case of open normal subgroups considered in \cite[Proposition~14]{LinEtAl}.

\begin{theorem}\label{thm:closedgroupquotient}
Let $U$ be a topological group, let $N$ be a normal subgroup of $U$, and let $G$ be a topological rough group with respect to $N$. Suppose that the restriction $q|_{GN}:GN\to q(G)$ is a closed mapping, where $q(G)$ has the subspace topology of $U/N$. Then for every rough subgroup $H$ of $G$, the closure $H_\tau^c$ of $H$ in $GN$ is a topological rough group with respect to $N$. Moreover,
$$\overline{H_\tau^c}=\operatorname{cl}_{GN}(HN)=\operatorname{cl}_{\overline G}\overline H.$$
\end{theorem}

\begin{proof}
Put $F=\operatorname{cl}_{GN}H$ and $L=q(G)$, and let $p=q|_{GN}:GN\to L$. Since $p$ is continuous and closed, we have $p(F)=\operatorname{cl}_L p(H)$. Indeed, continuity gives $p(F)\subseteq\operatorname{cl}_L p(H)$, while closedness of $p(F)$ and the inclusion $p(H)\subseteq p(F)$ give the reverse inclusion.

Since $p(H)$ is a subgroup of the topological group $L$, its closure $\operatorname{cl}_L p(H)$ is also a subgroup of $L$. Thus $p(F)$ is a subgroup of $L$. By Theorem~\ref{thm:quotientclosure}, $F$ is a topological rough group with respect to $N$.

Furthermore, since $GN=q^{-1}(L)$ is saturated with respect to $N$ and $q$ is an open mapping, $p:GN\to L$ is an open mapping. For any open continuous mapping $p$, one has $p^{-1}(\operatorname{cl}_L B)=\operatorname{cl}_{GN}(p^{-1}(B))$ for every $B\subseteq L$. Applying this identity to $B=p(H)$, we obtain
$$\begin{aligned}
\overline F&=p^{-1}(p(F))\\
&=p^{-1}(\operatorname{cl}_L p(H))\\
&=\operatorname{cl}_{GN}(p^{-1}(p(H)))\\
&=\operatorname{cl}_{GN}(HN)=\operatorname{cl}_{\overline G}\overline H.
\end{aligned}$$
This completes the proof.
\end{proof}

\begin{corollary}\label{cor:compactopen}
Let $U$ be a Hausdorff topological group and let $N$ be a normal subgroup of $U$. If $N$ is compact or open, then for every topological rough group $G$ with respect to $N$ and every rough subgroup $H$ of $G$, the closure $H_\tau^c$ is a topological rough group with respect to $N$. In particular, if $H_\tau^c\subseteq G$, then $H_\tau^c$ is a topological rough subgroup of $G$.
\end{corollary}

\begin{proof}
If $N$ is compact, the natural quotient mapping $q:U\to U/N$ is closed, since $AN$ is closed in $U$ for every closed subset $A$ of $U$. The restriction of $q$ to the saturated subspace $GN=q^{-1}(q(G))$ is also closed. Indeed, if $C$ is closed in $GN$, write $C=GN\cap D$ with $D$ closed in $U$. Then $q(C)=q(G)\cap q(D)$ is closed in $q(G)$.

If $N$ is open, then $U/N$ is discrete, so $q|_{GN}:GN\to q(G)$ is closed. In either case, the result follows from Theorem~\ref{thm:closedgroupquotient} and Theorem~\ref{thm:quotientclosure}.
\end{proof}

When $N$ is open, the subgroup $HN$ is clopen in $U$, and the identity in Theorem~\ref{thm:closedgroupquotient} reduces to $\overline{H_\tau^c}=\overline H=HN$. Thus the theorem extends the corresponding upper-approximation identity in \cite[Proposition~14]{LinEtAl} from open normal subgroups to normal subgroups for which the relevant quotient mapping is closed, in particular to compact normal subgroups.

\subsection{A counterexample for a closed normal subgroup}

It is natural to ask whether compactness or openness of the normal subgroup in Corollary~\ref{cor:compactopen} can be weakened to closedness. The following example gives a negative answer, even when the ambient space is a connected, locally compact, metrizable Abelian topological group.

\begin{example}\label{ex:closednormal}
There exist a locally compact, connected, metrizable Abelian topological group $G$, a closed normal subgroup $N$ of $G$, and a topological rough subgroup $H$ of $G$ with respect to $N$ containing the identity, such that the closure $H_\tau^c$ is not a rough subgroup of $G$.
\end{example}

\begin{proof}
Let $U=G=\mathbb R^2$, endowed with the usual Euclidean topology and the additive group operation. Put $N=\{0\}\times\mathbb R$. Clearly, $N$ is a closed normal subgroup of $G$. Let $R$ be the equivalence relation induced by $N$. Then the natural quotient homomorphism can be identified with the first coordinate projection $q:\mathbb R^2\to\mathbb R$, $q(x,y)=x$.

Let $\mathbb Q=\{q_n:n\in\mathbb N\}$ be an enumeration of the rational numbers, where $\mathbb N$ is the set of positive integers. Put
$$D=\{(0,0)\}\cup\{(q_n,n),(-q_n,-n):n\in\mathbb N\}.$$
Clearly, $D$ is symmetric and $q(D)=\mathbb Q$. Moreover, $D$ is closed in $\mathbb R^2$, since every bounded horizontal strip meets $D$ in only finitely many points.

Fix $\alpha=\sqrt2$, and let $\{r_n:n\in\mathbb N\}$ be a sequence of distinct positive rational numbers converging to $\alpha$. Put $A=\{(r_n,0),(-r_n,0):n\in\mathbb N\}$ and $H=D\cup A$. Then $H$ is symmetric, $(0,0)\in H$, and $q(H)=\mathbb Q$. Since $\mathbb Q$ is a subgroup of $\mathbb R$, Lemma~\ref{lem:quotient} implies that $H$ is a rough subgroup of $G$ with respect to $N$. Since $G$ is a topological group carrying the usual Euclidean topology, $H$ is a topological rough subgroup of $G$.

Since $D$ is closed and the only accumulation points of $A$ outside $A$ are $(\alpha,0)$ and $(-\alpha,0)$, we have
$$H_\tau^c=\operatorname{cl}_{\mathbb R^2}H=H\cup\{(\alpha,0),(-\alpha,0)\}.$$
Consequently, $q(H_\tau^c)=\mathbb Q\cup\{\alpha,-\alpha\}$. This set is not a subgroup of $\mathbb R$, since $2\alpha\notin\mathbb Q\cup\{\alpha,-\alpha\}$. By Theorem~\ref{thm:quotientclosure}, $H_\tau^c$ is not a rough subgroup of $G$.
\end{proof}

\begin{remark}
Example~\ref{ex:closednormal} also shows that the closure property may fail even if the ambient rough group is an ordinary topological group and the approximation relation is closed in $G\times G$. Indeed, the equivalence relation $R$ in this example is the inverse image of the diagonal of $\mathbb R\times\mathbb R$ under the continuous mapping $q\times q$. Moreover, although $q$ is open, it is not closed, as $D$ is closed and $q(D)=\mathbb Q$ is not closed in $\mathbb R$.
\end{remark}

\subsection{The closure-preservation property in Euclidean vector groups}

The preceding example leads to a characterization of the closure-preservation property for approximation spaces induced by linear subspaces of finite-dimensional Euclidean vector groups.

\begin{theorem}\label{thm:euclidean}
Let $U=\mathbb R^n$, where $n\geq1$, and let $N$ be a linear subspace of $U$. Then the following conditions are equivalent:
\begin{enumerate}
\item For every rough subgroup $H$ of $U$ with respect to $N$, the closure of $H$ in $U$ is a rough subgroup of $U$ with respect to $N$.
\item Either $N=\{0\}$ or $N=U$.
\end{enumerate}
\end{theorem}

\begin{proof}
$(1)\Rightarrow(2)$. Suppose that $\{0\}\subsetneq N\subsetneq U$. Choose $u\in N\setminus\{0\}$ and $v\in U\setminus N$, and put $P=\operatorname{span}\{u,v\}$. Since $u$ and $v$ are linearly independent, $P$ is a two-dimensional closed linear subspace of $U$. Moreover, $P\cap N=\mathbb Ru$.

Define a linear homeomorphism $\varphi:\mathbb R^2\to P$ by $\varphi(x,y)=xv+yu$. Let $H_0$ be the rough subgroup constructed in Example~\ref{ex:closednormal}, and put $H=\varphi(H_0)$. Write $q:U\to U/N$ for the natural quotient homomorphism. Since $q(u)=0$ and $q(v)\neq0$, we have $q(H)=\{r q(v):r\in\mathbb Q\}$, which is a subgroup of $U/N$. Moreover, $H$ is symmetric. Hence $H$ is a rough subgroup of $U$ with respect to $N$, by Lemma~\ref{lem:quotient}.

Since $P$ is closed in $U$, $\operatorname{cl}_U H=\varphi(\operatorname{cl}_{\mathbb R^2}H_0)$. Therefore
$$q(\operatorname{cl}_U H)=\{r q(v):r\in\mathbb Q\cup\{\sqrt2,-\sqrt2\}\}.$$
As $q(v)\neq0$ in the quotient real vector space $U/N$, the mapping $r\mapsto r q(v)$ is injective. Hence $q(\operatorname{cl}_U H)$ is not a subgroup of $U/N$, because it contains $\sqrt2 q(v)$ but does not contain $2\sqrt2 q(v)$. By Lemma~\ref{lem:quotient}, $\operatorname{cl}_U H$ is not a rough subgroup of $U$, contradicting (1).

$(2)\Rightarrow(1)$. If $N=\{0\}$, every rough subgroup of $U$ is an ordinary subgroup of $U$, whose closure is a topological subgroup. If $N=U$, every nonempty symmetric subset of $U$ is a rough subgroup. Since the closure of a symmetric subset of a topological group is symmetric, the closure of every rough subgroup of $U$ is again a rough subgroup.
\end{proof}

\begin{remark}
Theorems~\ref{thm:closurecriterion} and \ref{thm:quotientclosure} give general and quotient-group closure criteria. Theorems~\ref{thm:closedquotient} and \ref{thm:closedgroupquotient} establish sufficient conditions based on closed approximation quotient mappings. Example~\ref{ex:closednormal} shows that closedness of the normal subgroup alone is insufficient, and Theorem~\ref{thm:euclidean} gives a complete characterization in the case of linear subspaces of Euclidean vector groups.
\end{remark}

\section{Closedness of open rough subgroups}\label{sec:openclosed}

We now consider Question~6 of \cite{LinEtAl}, concerning the closedness of an open topological rough subgroup in the ambient rough group.

\subsection{Closure estimates for open rough subgroups}\label{sec:estimates}

We first establish two local closure estimates. Neither estimate requires the ambient rough group to be an ordinary group or the approximation relation to be induced by a normal subgroup.

\begin{lemma}\label{lem:local}
Let $G$ be a topological rough group and let $H$ be a rough subgroup of $G$. Then the following statements hold:
\begin{enumerate}
\item If $e\in\operatorname{int}_{\overline G}H$, then $H^c\subseteq H^2\cap G$.
\item If $e\in\operatorname{int}_{\overline G}H^2$, then $H^c\subseteq H^3\cap G$.
\end{enumerate}
\end{lemma}

\begin{proof}
Take an arbitrary $x\in H^c$. Since $G$ is a topological rough group, the mapping $L_{x^{-1}}:G\to\overline G$, defined by $L_{x^{-1}}(y)=x^{-1}y$, is continuous and satisfies $L_{x^{-1}}(x)=e$.

(1) Suppose that $e\in\operatorname{int}_{\overline G}H$. By the continuity of $L_{x^{-1}}$, there exists an open neighborhood $V$ of $x$ in $G$ such that $x^{-1}V\subseteq H$. Since $x\in H^c$, we can choose $h\in V\cap H$. Put $a=x^{-1}h$. Then $a\in H$ and, by associativity, $xa=h$. Hence $x=(xa)a^{-1}=ha^{-1}\in H^2$, since $a^{-1}\in H$.

(2) Suppose that $e\in\operatorname{int}_{\overline G}H^2$. Similarly, there exists an open neighborhood $V$ of $x$ in $G$ such that $x^{-1}V\subseteq H^2$. Choose $h\in V\cap H$. Then there exist $a,b\in H$ such that $x^{-1}h=ab$. By associativity, $h=x(x^{-1}h)=x(ab)=(xa)b$, and therefore $hb^{-1}=xa$. It follows that $x=(hb^{-1})a^{-1}\in H^3$. Consequently, $H^c\subseteq H^3\cap G$.
\end{proof}

\begin{theorem}\label{thm:estimate}
Let $G$ be a topological rough group such that $G$ is open in $\overline G$ and $e\in G$. If $H$ is an open topological rough subgroup of $G$, then
$$H\subseteq H^c\subseteq H^3\cap G.$$
Moreover, if $e\in H$, then $H^c\subseteq H^2\cap G$.
\end{theorem}

\begin{proof}
Since $H$ is open in $G$ and $G$ is open in $\overline G$, the set $H$ is open in $\overline G$. Fix an arbitrary $a\in H$. Since $L_a(e)=a\in H$ and the mapping $L_a:G\to\overline G$ is continuous, there exists an open neighborhood $V$ of $e$ in $G$ such that $aV\subseteq H$.

For every $v\in V$, we have $av\in H$ and $v=a^{-1}(av)\in H^2$, since $a^{-1}\in H$. Thus $V\subseteq H^2$. Moreover, $V$ is open in $\overline G$, and hence $e\in\operatorname{int}_{\overline G}H^2$. By Lemma~\ref{lem:local}, we obtain $H^c\subseteq H^3\cap G$.

If $e\in H$, then $e\in\operatorname{int}_{\overline G}H$, and another application of Lemma~\ref{lem:local} yields $H^c\subseteq H^2\cap G$.
\end{proof}

\begin{corollary}\label{cor:closed}
Let $G$ be a topological rough group such that $G$ is open in $\overline G$ and $e\in G$, and let $H$ be an open topological rough subgroup of $G$. Then $H$ is closed in $G$ if any of the following conditions holds:
\begin{enumerate}
\item $H^3\cap G=H$;
\item $H^3=H$;
\item $e\in H$ and $H^2\cap G=H$;
\item $H$ is an ordinary group under the given operation.
\end{enumerate}
\end{corollary}

\begin{proof}
Statements (1) and (3) follow directly from Theorem~\ref{thm:estimate}. Statement (2) follows from (1), and (4) follows from (3), since an ordinary group $H$ has $e\in H$ and $H^2=H$.
\end{proof}

\begin{remark}
Corollary~\ref{cor:closed} strengthens \cite[Theorem~12]{LinEtAl}. Indeed, the ambient space need not be an ordinary topological group, and the approximation relation need not be induced by an open normal subgroup. Moreover, the condition $H^3=H$ can be weakened to $H^3\cap G=H$. The hypotheses that $G$ is open in $\overline G$ and that $e\in G$ are automatic when $G$ is an ordinary topological group regarded as the universe of the approximation space.
\end{remark}

\subsection{Relative saturation and connected equivalence classes}\label{sec:saturation}

Recall from Definition~\ref{def:sat} that a subset $A$ of $G$ is relatively $R$-saturated in $G$ if $A=G\cap\overline A$. This notion, which was used to establish intersection preservation in Section~\ref{sec:intersection}, also yields a sufficient condition for closedness.

\begin{theorem}\label{thm:opensaturation}
Let $G$ be a topological rough group such that $G$ is open in $\overline G$ and $e\in G$. If $H$ is an open topological rough subgroup of $G$ which is relatively $R$-saturated in $G$, then $H$ is closed in $G$.
\end{theorem}

\begin{proof}
Since $H$ is a rough subgroup of $G$, we have $e\in\overline H$ and $H^2\subseteq\overline H$. As $H$ is relatively $R$-saturated in $G$, it follows that $e\in G\cap\overline H=H$ and $H^2\cap G\subseteq\overline H\cap G=H$. By Theorem~\ref{thm:estimate}, we have
$$H\subseteq H^c\subseteq H^2\cap G\subseteq H.$$
Consequently, $H^c=H$, and hence $H$ is closed in $G$.
\end{proof}

If the intersections of equivalence classes with the ambient rough group are connected, then relative saturation is also necessary for an open rough subgroup to be closed.

\begin{theorem}\label{thm:connected}
Let $G$ be a topological rough group such that $G$ is open in $\overline G$ and $e\in G$. Suppose that $C\cap G$ is connected for every equivalence class $C\in U/R$ meeting $G$. Then, for every open topological rough subgroup $H$ of $G$, the following conditions are equivalent:
\begin{enumerate}
\item $H$ is closed in $G$;
\item $H$ is relatively $R$-saturated in $G$, that is, $H=G\cap\overline H$.
\end{enumerate}
\end{theorem}

\begin{proof}
$(1)\Rightarrow(2)$. Suppose that $H$ is closed in $G$. Since $H$ is also open in $G$, for every equivalence class $C\in U/R$, the set $H\cap C$ is both open and closed in $G\cap C$. If $H\cap C\neq\varnothing$, then, by the connectedness of $G\cap C$, we have $G\cap C\subseteq H$. Therefore, $G\cap\overline H\subseteq H$. As the reverse inclusion is always true, we obtain $H=G\cap\overline H$.

$(2)\Rightarrow(1)$ follows from Theorem~\ref{thm:opensaturation}.
\end{proof}

\subsection{Approximation spaces induced by normal subgroups}\label{sec:normal}

As in Sections~\ref{sec:intersection} and \ref{sec:closure}, let $U$ be a topological group, $N$ a normal subgroup of $U$, and $q:U\to U/N$ the natural quotient homomorphism. Recall that $\overline A=AN=q^{-1}(q(A))$ for every subset $A$ of $U$. Unless otherwise specified, subsets of $U$ carry the subspace topology, and $U/N$ is endowed with the quotient topology. We do not assume that $N$ is closed.

By Lemma~\ref{lem:quotient}, a nonempty symmetric subset $A$ of $U$ is a rough group with respect to $N$ if and only if $q(A)$ is a subgroup of $U/N$. In this case, $\overline A=AN$ is an ordinary subgroup of $U$.

\begin{theorem}\label{thm:quotient}
Let $U$ be a topological group, $N$ a normal subgroup of $U$, and $G$ a topological rough group with respect to $N$. Suppose that the restriction $q|_G:G\to q(G)$ is open, where $q(G)$ carries the subspace topology inherited from $U/N$. If $H$ is an open topological rough subgroup of $G$, then
$$H^c\subseteq G\cap HN.$$
In particular, if $H=G\cap HN$, then $H$ is closed in $G$.
\end{theorem}

\begin{proof}
By Lemma~\ref{lem:quotient}, both $q(G)$ and $q(H)$ are ordinary subgroups of $U/N$. Since $H$ is open in $G$ and $q|_G$ is open, $q(H)$ is an open subgroup of the topological group $q(G)$, and hence $q(H)$ is closed in $q(G)$. By the continuity of $q|_G$, the set $(q|_G)^{-1}(q(H))=G\cap HN$ is closed in $G$. As $H\subseteq G\cap HN$, it follows that $H^c\subseteq G\cap HN$.

In particular, if $H=G\cap HN$, then $H^c=H$.
\end{proof}

\begin{corollary}\label{cor:openrestriction}
Let $U$ be a topological group, $N$ a normal subgroup of $U$, and $G$ a topological rough group with respect to $N$. If $G$ is open in $\overline G=GN$, then every relatively $R$-saturated open topological rough subgroup of $G$ is closed in $G$.
\end{corollary}

\begin{proof}
Since $\overline G=q^{-1}(q(G))$ and $q$ is open, the restriction $q|_{\overline G}:\overline G\to q(G)$ is open. Indeed, for every open subset $W$ of $U$, we have $q(W\cap\overline G)=q(W)\cap q(G)$. Since $G$ is open in $\overline G$, the restriction $q|_G$ is also open. The conclusion follows from Theorem~\ref{thm:quotient} and the equality $\overline H=HN$.
\end{proof}

\begin{theorem}\label{thm:connectedquotient}
Let $U$ be a topological group, $N$ a normal subgroup of $U$, and $G$ a topological rough group with respect to $N$. Suppose that $q|_G:G\to q(G)$ is open and every nonempty set $G\cap xN$, where $x\in U$, is connected. Then, for every open topological rough subgroup $H$ of $G$, $H$ is closed in $G$ if and only if $H=G\cap HN$.
\end{theorem}

\begin{proof}
The sufficiency follows from Theorem~\ref{thm:quotient}. Conversely, suppose that $H$ is closed in $G$. For each $x\in H$, the set $H\cap xN$ is a nonempty clopen subset of the connected space $G\cap xN$. Therefore, $G\cap xN\subseteq H$. Consequently, $G\cap HN\subseteq H$, and hence $H=G\cap HN$.
\end{proof}

\begin{corollary}\label{cor:connectednormal}
Let $G$ be a topological group and $N$ a connected normal subgroup of $G$. Then, for every open topological rough subgroup $H$ of $G$ with respect to $N$, the following conditions are equivalent:
\begin{enumerate}
\item $H$ is closed in $G$;
\item $H=HN$;
\item $H=\overline H$.
\end{enumerate}
\end{corollary}

\begin{proof}
Since the natural quotient mapping $q:G\to G/N$ is open and every coset $xN$ is homeomorphic to the connected space $N$, the equivalence of (1) and (2) follows from Theorem~\ref{thm:connectedquotient}, applied with the whole group as the universe. The equivalence of (2) and (3) follows from the equality $\overline H=HN$.
\end{proof}

The preceding results concern the closedness of individual open rough subgroups. We now characterize the pairs $(G,N)$ for which every open rough subgroup of $G$ with respect to $N$ is closed.

\begin{theorem}\label{thm:allopen}
Let $G$ be a Hausdorff topological group and let $N$ be a normal subgroup of $G$. Then the following conditions are equivalent:
\begin{enumerate}
\item Every open topological rough subgroup of $G$ with respect to $N$ is closed in $G$.
\item Every open topological rough subgroup of $G$ with respect to $N$ containing $e$ is closed in $G$.
\item Either $G$ is discrete or $N=\{e\}$.
\end{enumerate}
\end{theorem}

\begin{proof}
The implication $(1)\Rightarrow(2)$ is obvious.

$(2)\Rightarrow(3)$. Suppose, to the contrary, that $G$ is not discrete and $N\neq\{e\}$. Choose $a\in N\setminus\{e\}$ and put $H=G\setminus\{a,a^{-1}\}$. Clearly, $H$ is symmetric and $e\in H$. Since $\{a,a^{-1}\}\subseteq N$ and $e\in H$, every coset of $N$ meets $H$. Consequently, $\overline H=HN=G$. In particular, $H^2\subseteq\overline H$, and hence $H$ is a rough subgroup of $G$.

Since $G$ is Hausdorff, the set $\{a,a^{-1}\}$ is closed in $G$, so $H$ is open in $G$. However, $H$ is not closed in $G$. Otherwise, $\{a,a^{-1}\}$ would be a nonempty finite open subset of $G$. Since $G$ is Hausdorff, every singleton in this finite open set would be open in $G$. By the homogeneity of $G$, this would imply that $G$ is discrete, a contradiction.

$(3)\Rightarrow(1)$. If $G$ is discrete, then every subset of $G$ is closed. If $N=\{e\}$, then $\overline H=H$ for every subset $H$ of $G$. Consequently, every rough subgroup of $G$ with respect to $N$ is an ordinary subgroup of $G$. Since every open subgroup of a topological group is closed, the conclusion follows.
\end{proof}

\begin{corollary}\label{cor:dense}
Let $G$ be a non-discrete Hausdorff topological group and let $N$ be a nontrivial normal subgroup of $G$. Then $G$ contains a proper dense open topological rough subgroup $H$ with respect to $N$ such that $e\in H$ and $\overline H=G$.
\end{corollary}

\begin{proof}
By the proof of Theorem~\ref{thm:allopen}, for any $a\in N\setminus\{e\}$ the set $H=G\setminus\{a,a^{-1}\}$ is a proper open rough subgroup of $G$ with $e\in H$ and $\overline H=G$. Since a non-discrete Hausdorff topological group has no nonempty finite open subset, $\operatorname{int}_G\{a,a^{-1}\}=\varnothing$. Therefore $\operatorname{cl}_G H=G$, as required.
\end{proof}

\begin{remark}
Theorem~\ref{thm:allopen} shows that the classical assertion that every open subgroup is closed fails for every nontrivial normal-subgroup-induced approximation relation on a non-discrete Hausdorff topological group. In particular, neither compactness nor discreteness of the normal subgroup alone suffices to ensure that every open rough subgroup is closed. No closedness assumption on the normal subgroup is needed in the characterization.
\end{remark}

\subsection{A counterexample and concluding remarks}\label{sec:example}

The following example shows that the hypothesis that $G$ is open in $\overline G$ cannot simply be omitted in Corollary~\ref{cor:closed}.

\begin{example}\label{ex:notclosed}
There exist a metrizable strongly topological rough group $G$ with $e\in G$ and an open topological rough subgroup $H$ of $G$ such that $H^2=H$, but $H$ is not closed in $G$.
\end{example}

\begin{proof}
Let $U=\mathbb R\times\mathbb Z_2$ be endowed with the usual product topology, where $\mathbb Z_2$ is the discrete cyclic group of order two, and let $N=\mathbb R\times\{0\}$. Consider the approximation relation on $U$ induced by the open normal subgroup $N$. Put
$$G=(\mathbb Q\cup\{\sqrt{2},-\sqrt{2}\})\times\{0\},
\qquad H=\mathbb Q\times\{0\}.$$

Clearly, $G$ and $H$ are nonempty symmetric subsets of $U$, and $\overline G=GN=N=HN=\overline H$. Moreover, $G^2\subseteq N$ and $H^2=H$. Thus $G$ is a rough group with respect to $N$ and $H$ is a rough subgroup of $G$. The restrictions of the continuous multiplication and inversion mappings of $U$ make $G$ and $H$ topological rough groups. Furthermore, the restriction of the continuous triple multiplication mapping on $U$ to $G_0^3$ shows that $G$ is strongly topological. As a subspace of the metrizable space $U$, the space $G$ is metrizable.

Clearly, $e=(0,0)\in H$. Since $G\setminus H=\{(\sqrt{2},0),(-\sqrt{2},0)\}$ is closed in $G$, the set $H$ is open in $G$. However, by the density of $\mathbb Q$ in $\mathbb R$, we have $H^c=G\neq H$. Consequently, $H$ is not closed in $G$. Notice that $G$ is not open in $\overline G=N$.
\end{proof}

\begin{remark}
The formulation of Question~6 in \cite{LinEtAl} contains a repeated reference to a topological rough subgroup. In accordance with the subsequent Theorem~12 of that paper, our principal interpretation is that $H$ is an open topological rough subgroup of $G$. If instead $H$ is only assumed to be open in an intermediate topological rough subgroup $K$ of $G$, the closedness of $H$ in $K$ does not in general imply its closedness in $G$.

For instance, consider the ordinary topological group $G=\mathbb R\times\mathbb Z$, the subgroup $K=\mathbb Q\times\mathbb Z$, and the subgroup $H=\mathbb Q\times\{0\}$. Then $H$ is a proper open and closed subgroup of $K$, but it is not closed in $G$. Of course, if $K$ is closed in $G$ and $H$ satisfies any of the preceding closedness criteria in $K$, then $H$ is closed in $G$. If $K$ is open in $G$, then every open subset of $K$ is open in $G$, and the above criteria can be applied directly to $H$ in $G$ whenever their remaining hypotheses hold.
\end{remark}

\begin{remark}
Theorems~\ref{thm:estimate} and \ref{thm:opensaturation} provide sufficient conditions for the closedness of open rough subgroups in general topological rough groups. Theorem~\ref{thm:connected} gives a characterization in terms of relative saturation, while Theorem~\ref{thm:quotient} and Corollary~\ref{cor:connectednormal} give corresponding results for approximation relations induced by normal subgroups. Theorem~\ref{thm:allopen} establishes a complete characterization of the universal closedness property in the latter setting. Together with Example~\ref{ex:notclosed}, these results give several answers to Question~6 of \cite{LinEtAl}.
\end{remark}

\end{document}